\documentclass[11pt]{article}
\usepackage[a4paper,margin=1in]{geometry}
\usepackage{amsmath,amssymb,amsthm,mathtools}
\usepackage[T1]{fontenc}
\usepackage{lmodern}
\usepackage{microtype}
\usepackage{cite}
\usepackage{url}
\usepackage[hidelinks]{hyperref}
\hypersetup{pdftitle={Fuzzy Ando--Hiai Inequalities},pdfauthor={Wasim Audeh; Hamid Reza Moradi; Mona Moradi}}
\usepackage{booktabs}
\newtheorem{theorem}{Theorem}[section]
\newtheorem{corollary}[theorem]{Corollary}
\newtheorem{proposition}[theorem]{Proposition}
\theoremstyle{definition}
\newtheorem{example}[theorem]{Example}

\title{Fuzzy Ando--Hiai Inequalities}
\author{%
\begin{tabular}{ccc}
Wasim Audeh$^{1}$ & Hamid Reza Moradi$^{2}$ & Mona Moradi$^{3}$ \\[-1pt]
{\small ORCID: \href{https://orcid.org/0000-0003-4603-4188}{0000-0003-4603-4188}} &
{\small ORCID: \href{https://orcid.org/0000-0002-0233-0455}{0000-0002-0233-0455}} &
{\small ORCID: \href{https://orcid.org/0000-0003-4434-2099}{0000-0003-4434-2099}}
\end{tabular}%
}
\date{}
\begin{document}
\maketitle
\begin{center}
{\small
$^{1}$Department of Mathematics, University of Petra,
Amman, Jordan\\
E-mail address: \texttt{waudeh@uop.edu.jo}\\[2pt]
$^{2}$Department of Mathematics, Mashhad Branch,
Islamic Azad University, Mashhad, Iran\\
E-mail addresses: \texttt{hrmoradi.68@gmail.com};
\texttt{hrmoradi@mshdiau.ac.ir}\\[2pt]
$^{3}$Department of Computer Engineering, University of Torbat Heydarieh,
Torbat Heydarieh, Iran\\
E-mail address: \texttt{m.moradi0@torbath.ac.ir}\\[2pt]
Corresponding author: Hamid Reza Moradi}
\end{center}
\begin{abstract}
We define fuzzy matrix means by Zadeh's extension principle and prove an exact formula for their cuts. We use this formula to prove fuzzy forms of the Ando--Hiai log-majorization and implication, Seo's complementary inequality, and reverse inequalities with cut-dependent Kantorovich constants. The proofs reduce the fuzzy estimates to classical matrix inequalities on compact sets.
\end{abstract}

\noindent\textbf{Keywords:} fuzzy positive definite matrices; Zadeh extension principle; operator means; Ando--Hiai inequality; matrix power means; generalized Kantorovich constant.

\noindent\textbf{2020 Mathematics Subject Classification:} 03E72; 15A60; 47A63; 47A64.

\section{Introduction}

Let $d$ be a positive integer. We write $\mathbb M_d$ for the complex $d\times d$ matrices. We write $\mathbb P_d$ for the positive definite matrices in $\mathbb M_d$. Thus, $T\in\mathbb P_d$ if $T=T^*$ and $x^*Tx>0$ for every nonzero vector $x$. We use $n$ for the number of matrices in a tuple. The identity matrix is denoted by $I$. For Hermitian matrices $T_1$ and $T_2$, the Loewner order $T_1\leq T_2$ means that $T_2-T_1$ is positive semidefinite. For $T\in\mathbb P_d$ and $q\in\mathbb R$, we define $T^q$ by the spectral functional calculus. We write
\[
\lambda_1(T)\geq\lambda_2(T)\geq\cdots\geq\lambda_d(T)>0
\]
for the eigenvalues of $T$, counted with multiplicity. We also write $\lambda_{\min}(T)=\lambda_d(T)$. The operator norm satisfies $\|T\|=\lambda_1(T)$ for $T\in\mathbb P_d$. We use the standard eigenvalue perturbation bound
\[
|\lambda_j(T)-\lambda_j(T')|\leq\|T-T'\|,
\qquad j=1,\ldots,d,
\]
for Hermitian $T,T'$. See Bhatia \cite{Bhatia} for these matrix facts.

For $T_1,T_2\in\mathbb P_d$ and $0\leq\alpha\leq1$, the weighted operator geometric mean is
\begin{equation}\label{eq:geom}
T_1\sharp_\alpha T_2
=T_1^{1/2}\bigl(T_1^{-1/2}T_2T_1^{-1/2}\bigr)^\alpha T_1^{1/2}.
\end{equation}
The geometric mean at $\alpha=1/2$ was introduced by Pusz and Woronowicz. Kubo and Ando developed the general theory of operator means, which includes the weighted mean in \eqref{eq:geom} \cite{PuszWoronowicz,KuboAndo}. Further Ando-type inequalities involving operator means were obtained by Mi\'ci\'c and Moradi \cite{MicicMoradi}. We use \eqref{eq:geom} throughout. For $T_1,T_2\in\mathbb P_d$, we write $T_1\prec_{w\log}T_2$ if
\begin{equation}\label{eq:wlog}
\prod_{j=1}^{k}\lambda_j(T_1)\leq\prod_{j=1}^{k}\lambda_j(T_2),
\qquad k=1,\ldots,d.
\end{equation}
Thus, \eqref{eq:wlog} defines weak log-majorization. We write $T_1\prec_{\log}T_2$ if, in addition, equality holds in \eqref{eq:wlog} for $k=d$.

The next classical result is the main inequality used in Section~3. Ando and Hiai proved that, for $T_1,T_2\in\mathbb P_d$, $0\leq\alpha\leq1$, and $r\geq1$ \cite{AndoHiai},
\begin{equation}\label{eq:AH-log}
T_1^r\sharp_\alpha T_2^r\prec_{\log}
(T_1\sharp_\alpha T_2)^r.
\end{equation}
Related Ando--Hiai inequalities for the spectral geometric mean were studied by Moradi, Furuichi, and Sababheh \cite{MoradiFuruichiSababheh}.
The usual Ando--Hiai implication follows from the case $k=1$ in \eqref{eq:AH-log}. It states that
\begin{equation}\label{eq:AH-imp}
T_1\sharp_\alpha T_2\leq I
\quad\Longrightarrow\quad
T_1^r\sharp_\alpha T_2^r\leq I.
\end{equation}
Indeed, the hypothesis gives $\lambda_1(T_1\sharp_\alpha T_2)\leq1$. Therefore,
\[
\begin{aligned}
\lambda_1(T_1^r\sharp_\alpha T_2^r)
&\leq\lambda_1((T_1\sharp_\alpha T_2)^r)
&&\text{(by the $k=1$ case of \eqref{eq:AH-log})}\\
&=\lambda_1(T_1\sharp_\alpha T_2)^r
&&\text{(by spectral calculus)}\\
&\leq1
&&\text{(by the hypothesis).}
\end{aligned}
\]
Since $T_1^r\sharp_\alpha T_2^r$ is positive definite,
\[
\lambda_1(T_1^r\sharp_\alpha T_2^r)\leq1
\quad\Longleftrightarrow\quad
T_1^r\sharp_\alpha T_2^r\leq I,
\]
which proves \eqref{eq:AH-imp}. Seo proved the complementary inequality: if $T_1\sharp_\alpha T_2\leq I$ and $0<r\leq1$, then
\begin{equation}\label{eq:Seo}
T_1^r\sharp_\alpha T_2^r
\leq \bigl\|(T_1\sharp_\alpha T_2)^{-1}\bigr\|^{1-r}I.
\end{equation}
See Seo \cite[Theorem 2.1]{Seo}.

We also use weighted matrix power means. Let $n\geq2$ and let $\omega=(w_1,\ldots,w_n)$ be a probability vector. Thus, $w_j>0$ and $\sum_{j=1}^n w_j=1$. Lim and Pálfia introduced these means \cite{LimPalfia}. For $T_1,\ldots,T_n\in\mathbb P_d$ and $0<\alpha\leq1$, the weighted power mean $P_{\omega,\alpha}(T_1,\ldots,T_n)$ is the unique $T\in\mathbb P_d$ such that
\begin{equation}\label{eq:power-pos}
T=\sum_{j=1}^n w_j\bigl(T\sharp_\alpha T_j\bigr).
\end{equation}
For $-1\leq\alpha<0$, it is the unique $T\in\mathbb P_d$ such that
\begin{equation}\label{eq:power-neg}
T=\left(\sum_{j=1}^n w_j\bigl(T\sharp_{-\alpha}T_j\bigr)^{-1}\right)^{-1}.
\end{equation}
Equations \eqref{eq:power-pos} and \eqref{eq:power-neg} define the positive- and negative-parameter means, respectively. Hiai, Seo, and Wada recorded their monotonicity, congruence invariance, homogeneity, and normalization \cite[Theorem 2.1 and Example 2.4]{HiaiSeoWada}. We prove the norm continuity needed below. Suppose that $T_j^{(q)}\to T_j$ for each $j$. Put
\[
\varepsilon_q=\max_{1\leq j\leq n}
\left\|T_j^{-1/2}(T_j^{(q)}-T_j)T_j^{-1/2}\right\|.
\]
The estimate
\[
0\leq\varepsilon_q
\leq\max_{1\leq j\leq n}
\|T_j^{-1/2}\|^2\,\|T_j^{(q)}-T_j\|
\]
gives $\varepsilon_q\to0$. For all sufficiently large $q$,
\[
-\varepsilon_q I\leq T_j^{-1/2}(T_j^{(q)}-T_j)T_j^{-1/2}
\leq\varepsilon_q I.
\]
Congruence by $T_j^{1/2}$ gives
\[
(1-\varepsilon_q)T_j\leq T_j^{(q)}\leq(1+\varepsilon_q)T_j,
\qquad j=1,\ldots,n.
\]
Monotonicity and homogeneity yield
\[
\begin{aligned}
(1-\varepsilon_q)P_{\omega,\alpha}(T_1,\ldots,T_n)
&\leq P_{\omega,\alpha}(T_1^{(q)},\ldots,T_n^{(q)})\\
&\leq(1+\varepsilon_q)P_{\omega,\alpha}(T_1,\ldots,T_n).
\end{aligned}
\]
Consequently,
\[
-\varepsilon_q P_{\omega,\alpha}(T_1,\ldots,T_n)
\leq P_{\omega,\alpha}(T_1^{(q)},\ldots,T_n^{(q)})-P_{\omega,\alpha}(T_1,\ldots,T_n)
\leq\varepsilon_q P_{\omega,\alpha}(T_1,\ldots,T_n).
\]
Put
\[
D_q=P_{\omega,\alpha}(T_1^{(q)},\ldots,T_n^{(q)})-P_{\omega,\alpha}(T_1,\ldots,T_n),
\quad P_0=P_{\omega,\alpha}(T_1,\ldots,T_n).
\]
Then $D_q=D_q^*$ and
\[
-\varepsilon_qP_0\leq D_q\leq\varepsilon_qP_0,
\qquad 0\leq P_0\leq\|P_0\|I.
\]
Consequently,
\[
-\varepsilon_q\|P_0\|I\leq D_q\leq\varepsilon_q\|P_0\|I,
\]
and the spectral theorem gives
\[
\|D_q\|=\max\{|\lambda_1(D_q)|,|\lambda_d(D_q)|\}
\leq\varepsilon_q\|P_0\|.
\]
Thus,
\[
\left\|P_{\omega,\alpha}(T_1^{(q)},\ldots,T_n^{(q)})-P_{\omega,\alpha}(T_1,\ldots,T_n)\right\|
\leq\varepsilon_q\left\|P_{\omega,\alpha}(T_1,\ldots,T_n)\right\|.
\]
Since $\varepsilon_q\to0$,
\[
\lim_{q\to\infty}
\left\|P_{\omega,\alpha}(T_1^{(q)},\ldots,T_n^{(q)})-P_{\omega,\alpha}(T_1,\ldots,T_n)\right\|=0.
\]
Thus, the mean is norm-continuous.

For $T\in\mathbb P_d$, define its condition number by
\begin{equation}\label{eq:cond}
\kappa(T)=\frac{\|T\|}{\lambda_{\min}(T)}.
\end{equation}

For $h>1$ and $r>1$, Furuta defined the generalized Kantorovich constant \cite[Definition 1]{FurutaK}:
\begin{equation}\label{eq:K}
K(h,r)=\frac{h^r-h}{(r-1)(h-1)}
\left(\frac{r-1}{r}\frac{h^r-1}{h^r-h}\right)^r.
\end{equation}
The limit at $r=1$ is
\[
\lim_{r\downarrow1}K(h,r)
=\frac{h\log h}{h-1}\frac{h-1}{h\log h}=1.
\]
We set $K(h,1)=1$. Thus, $K(h,r)$ is continuous at $r=1$. We use it only for $h>1$ and $r\geq1$. Moradi, Furuichi, and Heydarbeygi obtained refinements of the operator Kantorovich inequality \cite{MoradiFuruichiHeydarbeygi}. Hiai, Seo, and Wada used $K(h,r)$ to prove reverse Ando--Hiai inequalities for weighted power means \cite[Theorem 5.2]{HiaiSeoWada}. Let $0<m<M$, $mI\leq T_j\leq MI$ for $j=1,\ldots,n$, and put $\kappa_0=M/m$. In each inequality, put $T_0=P_{\omega,\alpha}(T_1,\ldots,T_n)$ and use $\kappa(T_0)$ as in \eqref{eq:cond}. Then, for $r\geq1$, their inequalities state that
\begin{align}
P_{\omega,\alpha}(T_1^r,\ldots,T_n^r)
&\leq K\bigl(\kappa_0\kappa(T_0),r\bigr)
K\bigl((\kappa_0\kappa(T_0))^\alpha,r\bigr)^{1/\alpha}
\lambda_{\min}(T_0)^{r-1}T_0,
&&0<\alpha\leq1,\label{eq:Hiai-pos}\\
P_{\omega,\alpha}(T_1^r,\ldots,T_n^r)
&\geq K\bigl(\kappa_0\kappa(T_0),r\bigr)^{-1}
K\bigl((\kappa_0\kappa(T_0))^{-\alpha},r\bigr)^{1/\alpha}
\|T_0\|^{r-1}T_0,
&&-1\leq\alpha<0.
\label{eq:Hiai-neg}
\end{align}
These are Hiai--Seo--Wada's two estimates \cite[Theorem 5.2]{HiaiSeoWada}. We use these known matrix inequalities. Our proof in Section~3 concerns their uniform constants on fuzzy cuts.

We now define the fuzzy inputs. The notion of a fuzzy set and its membership function goes back to Zadeh \cite{Zadeh1965}. A fuzzy positive definite matrix $\widetilde T_j$ is a fuzzy set on $\mathbb P_d$. Its membership function is a map $\mu_{\widetilde T_j}:\mathbb P_d\to[0,1]$. It is normal if
\[
\sup_{T\in\mathbb P_d}\mu_{\widetilde T_j}(T)=1.
\]
We require this membership function to be upper semicontinuous in the operator-norm topology. For $0<\eta\leq1$, define its $\eta$-cut by
\[
[\widetilde T_j]_\eta
=\{T\in\mathbb P_d:\mu_{\widetilde T_j}(T)\geq\eta\}.
\]
We also write $\mathcal T_{j,\eta}=[\widetilde T_j]_\eta$.
We assume that every positive cut is nonempty and compact. In particular, $[\widetilde T_j]_1\ne\varnothing$, so $\widetilde T_j$ is normal. A crisp matrix $T$ is identified with the membership function that equals $1$ at $T$ and $0$ elsewhere.

We use the minimum t-norm $a\wedge b=\min\{a,b\}$ to combine memberships. This is the standard minimum rule for fuzzy intersections \cite{SchweizerSklar,Zadeh1965}. It is a modelling choice. It specifies a noninteractive joint fuzzy input. For $n$ fuzzy inputs, define the joint membership function and its cut by
\[
\mu(T_1,\ldots,T_n)
=\min_{1\leq j\leq n}\mu_{\widetilde T_j}(T_j),
\qquad
\mathcal C_\eta=\prod_{j=1}^n[\widetilde T_j]_\eta.
\]
Then
\[
\{(T_1,\ldots,T_n):\mu(T_1,\ldots,T_n)\geq\eta\}
=\mathcal C_\eta,
\qquad 0<\eta\leq1.
\]
Let $F:\mathbb P_d^n\to\mathbb P_d$ be continuous. We denote its Zadeh extension by $\widetilde F$. Its membership function is \cite{Zadeh1965,Zadeh1975Extension}
\begin{equation}\label{eq:extension}
\mu_{\widetilde F(\widetilde T_1,\ldots,\widetilde T_n)}(T)
=\sup\{\mu(T_1,\ldots,T_n):F(T_1,\ldots,T_n)=T\},
\end{equation}
where the supremum over the empty set is $0$. In this paper, a continuous matrix mean is a norm-continuous map $F:\mathbb P_d^n\to\mathbb P_d$ that is monotone, congruence invariant, homogeneous, and normalized. For $n=2$, we use the Kubo--Ando notion of an operator mean. For the power means, we use the multivariable notion in Hiai, Seo, and Wada \cite{KuboAndo,HiaiSeoWada}. If $F$ is such a mean, we call $\widetilde F(\widetilde T_1,\ldots,\widetilde T_n)$ the fuzzy operator mean generated by $F$. The geometric and power means used below satisfy the following properties \cite{KuboAndo,LimPalfia,HiaiSeoWada}:
\begin{align*}
&T_j\leq T'_j\ (j=1,\ldots,n)
\quad\Longrightarrow\quad
F(T_1,\ldots,T_n)\leq F(T'_1,\ldots,T'_n),\\
&F(T_0^*T_1T_0,\ldots,T_0^*T_nT_0)=T_0^*F(T_1,\ldots,T_n)T_0
\quad\text{for every invertible }T_0,\\
&F(cT_1,\ldots,cT_n)=cF(T_1,\ldots,T_n)\quad(c>0),
\qquad F(I,\ldots,I)=I.
\end{align*}
The geometric mean originates in the work of Pusz and Woronowicz \cite{PuszWoronowicz}. Kubo and Ando developed its general operator-mean setting \cite{KuboAndo}. Lim and P\'alfia introduced the matrix power means \cite{LimPalfia}; the properties used here are recorded in Hiai, Seo, and Wada \cite[Example 2.4]{HiaiSeoWada}. The cut formula below requires only continuity. For a continuous map $G:\mathbb P_d\to\mathbb P_d$, we write $\widetilde G(\widetilde T)$ for its Zadeh extension. In particular, $T_0^*\widetilde T T_0$, $c\widetilde T$, $\widetilde T^{-1}$, and $\widetilde T^{\,r}$ denote the extensions of $T\mapsto T_0^*TT_0$, $T\mapsto cT$, $T\mapsto T^{-1}$, and $T\mapsto T^r$, respectively. Section~2 proves the cut formula and the properties used later.

\section{Fuzzy operator means}

Fuzzy weighted means for fuzzy numbers were studied by Wang and Luo \cite{WangLuo}. Those constructions act on scalar fuzzy numbers. Here, we apply the Zadeh extension principle to positive definite matrix means.

\subsection{The cut formula}

By the definition of $\mu$,
\[
\{(T_1,\ldots,T_n):\mu(T_1,\ldots,T_n)\geq\eta\}
=\mathcal C_\eta,
\qquad 0<\eta\leq1.
\]
The set $\mathcal C_\eta$ is a finite product of nonempty compact sets. Hence, it is compact and nonempty. The joint membership function $\mu$ is upper semicontinuous because it is the finite minimum of upper semicontinuous functions. More explicitly, its $\eta$-superlevel set is $\mathcal C_\eta$ for $0<\eta\leq1$, is empty for $\eta>1$, and is the whole domain for $\eta\leq0$. The next proposition gives the exact cuts of a fuzzy image. It reduces each fuzzy estimate below to an estimate on a compact set.

\begin{proposition}\label{prop:cut-extension}
Let $F:\mathbb P_d^n\to\mathbb P_d$ be continuous. Then, for every $0<\eta\leq1$,
\begin{equation}\label{eq:imagecut}
[\widetilde F(\widetilde T_1,\ldots,\widetilde T_n)]_\eta
=\{F(T_1,\ldots,T_n):(T_1,\ldots,T_n)\in\mathcal C_\eta\}.
\end{equation}
In particular, the fuzzy image is normal and upper semicontinuous. Every positive cut is nonempty and compact.
\end{proposition}

\begin{proof}
We first prove the inclusion from right to left. Let $T=F(T_1,\ldots,T_n)$ for a tuple in $\mathcal C_\eta$. Then
\[
\mu(T_1,\ldots,T_n)=\min_j\mu_{\widetilde T_j}(T_j)\geq\eta,
\]
so $\mu_{\widetilde F(\widetilde T_1,\ldots,\widetilde T_n)}(T)\geq\eta$ by \eqref{eq:extension}.

Next, we prove the reverse inclusion. Suppose that
$\mu_{\widetilde F(\widetilde T_1,\ldots,\widetilde T_n)}(T)\geq\eta$.
For each positive integer $q$, choose a tuple $Z_q$ such that
$F(Z_q)=T$ and $\mu(Z_q)>\eta-1/q$.
If $q\geq2/\eta$, then
\[
\mu(Z_q)>\eta-1/q\geq\eta/2,
\]
so $Z_q\in\mathcal C_{\eta/2}$.
The set $\mathcal C_{\eta/2}$ is compact. Hence, there are indices $q_\ell$ and a tuple $Z$ such that $Z_{q_\ell}\to Z$. Since $q_\ell\to\infty$, upper semicontinuity of $\mu$ and continuity of $F$ give
\[
\mu(Z)
\geq\limsup_{\ell\to\infty}\mu(Z_{q_\ell})
\geq\eta,
\qquad
F(Z)=\lim_{\ell\to\infty}F(Z_{q_\ell})=T.
\]
Thus, $Z\in\mathcal C_\eta$, which proves the reverse inclusion. Finally, \eqref{eq:imagecut} gives
\[
[\widetilde F(\widetilde T_1,\ldots,\widetilde T_n)]_\eta=F(\mathcal C_\eta).
\]
Since $F$ is continuous and $\mathcal C_\eta$ is nonempty and compact, $F(\mathcal C_\eta)$ is nonempty and compact. In particular, the 1-cut is nonempty, so the extension is normal. Every cut with $0<\eta\leq1$ is compact and hence closed. The superlevel sets are empty for $\eta>1$ and equal to the whole domain for $\eta\leq0$. Thus, the extension is upper semicontinuous.
\end{proof}

The next proposition records two basic properties of the extension. These properties show that the construction preserves the order of fuzzy inputs and agrees with the ordinary map on crisp inputs.

\begin{proposition}\label{prop:extension-properties}
Let $F:\mathbb P_d^n\to\mathbb P_d$ be continuous.
\begin{itemize}
\item[(i)] If $\mu_{\widetilde T_j}(T)\leq\mu_{\widetilde T'_j}(T)$ for every $T\in\mathbb P_d$ and $j=1,\ldots,n$, then
\[
\mu_{\widetilde F(\widetilde T_1,\ldots,\widetilde T_n)}(T)
\leq
\mu_{\widetilde F(\widetilde T_1',\ldots,\widetilde T_n')}(T)
\]
for every $T\in\mathbb P_d$.
\item[(ii)] If each input is crisp at $T_j$, then $\widetilde F(\widetilde T_1,\ldots,\widetilde T_n)$ is crisp at $F(T_1,\ldots,T_n)$.
\end{itemize}
\end{proposition}

\begin{proof}
We first prove (i). By the extension formula,
\[
\begin{aligned}
\mu_{\widetilde F(\widetilde T_1,\ldots,\widetilde T_n)}(T)
&=\sup_{F(T_1,\ldots,T_n)=T}\min_j\mu_{\widetilde T_j}(T_j)\\
&\leq\sup_{F(T_1,\ldots,T_n)=T}\min_j\mu_{\widetilde T'_j}(T_j)\\
&=\mu_{\widetilde F(\widetilde T_1',\ldots,\widetilde T_n')}(T).
\end{aligned}
\]
This proves (i).

Now, we prove (ii). The joint membership function of crisp inputs is
\[
\mu(T_1',\ldots,T_n')=
\begin{cases}
1,&(T_1',\ldots,T_n')=(T_1,\ldots,T_n),\\
0,&\text{otherwise}.
\end{cases}
\]
Hence, the extension formula gives
\[
\mu_{\widetilde F(\widetilde T_1,\ldots,\widetilde T_n)}(T)
=\sup_{F(T_1',\ldots,T_n')=T}\mu(T_1',\ldots,T_n')
=\begin{cases}
1,&T=F(T_1,\ldots,T_n),\\
0,&T\ne F(T_1,\ldots,T_n).
\end{cases}
\]
\end{proof}

\subsection{Fuzzy geometric means}

Let $0\leq\alpha\leq1$. The fuzzy weighted geometric mean is the extension of the ordinary weighted geometric mean:
\begin{equation*}
\widetilde T_1\mathbin{\widetilde{\sharp}_{\alpha}}\widetilde T_2
:=\widetilde{\sharp}_{\alpha}(\widetilde T_1,\widetilde T_2).
\end{equation*}
By Proposition~\ref{prop:cut-extension},
\begin{equation}\label{eq:fuzzy-geom-cut}
[\widetilde T_1\mathbin{\widetilde{\sharp}_{\alpha}}\widetilde T_2]_\eta
=\{T_1\sharp_\alpha T_2:T_j\in\mathcal T_{j,\eta},\ j=1,2\}.
\end{equation}

The next proposition gives the main identities of this fuzzy mean. The corresponding matrix identities follow from the Kubo--Ando theory of the geometric mean \cite{PuszWoronowicz,KuboAndo}.

\begin{proposition}\label{prop:fuzzy-geom-properties}
Let $\widetilde T_1$ and $\widetilde T_2$ be fuzzy positive definite matrices, let $0\leq\alpha\leq1$, let $c>0$, and let $T_0$ be invertible. Then the following statements hold:
\begin{itemize}
\item[(i)]
\[
\widetilde T_1\mathbin{\widetilde{\sharp}_{0}}\widetilde T_2=\widetilde T_1,
\qquad
\widetilde T_1\mathbin{\widetilde{\sharp}_{1}}\widetilde T_2=\widetilde T_2,
\]
and
\[
\widetilde T_1\mathbin{\widetilde{\sharp}_{\alpha}}\widetilde T_2
=\widetilde T_2\mathbin{\widetilde{\sharp}_{1-\alpha}}\widetilde T_1.
\]
\item[(ii)]
\[
(T_0^*\widetilde T_1T_0)\mathbin{\widetilde{\sharp}_{\alpha}}(T_0^*\widetilde T_2T_0)
=T_0^*(\widetilde T_1\mathbin{\widetilde{\sharp}_{\alpha}}\widetilde T_2)T_0.
\]
\item[(iii)]
\[
(c\widetilde T_1)\mathbin{\widetilde{\sharp}_{\alpha}}(c\widetilde T_2)
=c(\widetilde T_1\mathbin{\widetilde{\sharp}_{\alpha}}\widetilde T_2).
\]
\item[(iv)]
\[
(\widetilde T_1\mathbin{\widetilde{\sharp}_{\alpha}}\widetilde T_2)^{-1}
=\widetilde T_1^{-1}\mathbin{\widetilde{\sharp}_{\alpha}}\widetilde T_2^{-1}.
\]
\end{itemize}
\end{proposition}

\begin{proof}
For a fuzzy matrix $\widetilde T$, its membership function is recovered from its positive cuts by
\[
\mu_{\widetilde T}(T)=\sup\{\eta\in(0,1]:T\in[\widetilde T]_\eta\},
\]
where the supremum of the empty set is $0$. Thus, equality of all positive cuts implies equality of fuzzy matrices.

We first prove (i). For each $\eta$, \eqref{eq:fuzzy-geom-cut} and the ordinary identities give
\[
[\widetilde T_1\mathbin{\widetilde{\sharp}_{0}}\widetilde T_2]_\eta
=\{T_1\sharp_0T_2:T_j\in\mathcal T_{j,\eta}\}
=\mathcal T_{1,\eta},
\]
and similarly
$[\widetilde T_1\mathbin{\widetilde{\sharp}_{1}}\widetilde T_2]_\eta=\mathcal T_{2,\eta}$.
Also,
\[
\begin{aligned}
[\widetilde T_1\mathbin{\widetilde{\sharp}_{\alpha}}\widetilde T_2]_\eta
&=\{T_1\sharp_\alpha T_2:T_j\in\mathcal T_{j,\eta}\}\\
&=\{T_2\sharp_{1-\alpha}T_1:T_j\in\mathcal T_{j,\eta}\}\\
&=[\widetilde T_2\mathbin{\widetilde{\sharp}_{1-\alpha}}\widetilde T_1]_\eta.
\end{aligned}
\]

Now, we prove (ii). The congruence identity for the ordinary geometric mean yields
\[
\begin{aligned}
&[(T_0^*\widetilde T_1T_0)\mathbin{\widetilde{\sharp}_{\alpha}}(T_0^*\widetilde T_2T_0)]_\eta\\
&=\{(T_0^*T_1T_0)\sharp_\alpha(T_0^*T_2T_0):T_j\in\mathcal T_{j,\eta}\}\\
&=\{T_0^*(T_1\sharp_\alpha T_2)T_0:T_j\in\mathcal T_{j,\eta}\}\\
&=[T_0^*(\widetilde T_1\mathbin{\widetilde{\sharp}_{\alpha}}\widetilde T_2)T_0]_\eta.
\end{aligned}
\]

We next prove (iii). Common positive homogeneity gives
\[
\begin{aligned}
&[(c\widetilde T_1)\mathbin{\widetilde{\sharp}_{\alpha}}(c\widetilde T_2)]_\eta\\
&=\{(cT_1)\sharp_\alpha(cT_2):T_j\in\mathcal T_{j,\eta}\}\\
&=c\{T_1\sharp_\alpha T_2:T_j\in\mathcal T_{j,\eta}\}\\
&=[c(\widetilde T_1\mathbin{\widetilde{\sharp}_{\alpha}}\widetilde T_2)]_\eta.
\end{aligned}
\]

Finally, we prove (iv). The inverse identity for the ordinary geometric mean gives
\[
\begin{aligned}
&[(\widetilde T_1\mathbin{\widetilde{\sharp}_{\alpha}}\widetilde T_2)^{-1}]_\eta\\
&=\{(T_1\sharp_\alpha T_2)^{-1}:T_j\in\mathcal T_{j,\eta}\}\\
&=\{T_1^{-1}\sharp_\alpha T_2^{-1}:T_j\in\mathcal T_{j,\eta}\}\\
&=[\widetilde T_1^{-1}\mathbin{\widetilde{\sharp}_{\alpha}}\widetilde T_2^{-1}]_\eta.
\end{aligned}
\]
This completes the proof.
\end{proof}

\subsection{Fuzzy power means}

Let $\omega=(w_1,\ldots,w_n)$ be a probability vector with $w_j>0$ and $\sum_{j=1}^n w_j=1$. The fuzzy weighted power mean is the extension of the matrix power mean:
\[
\widetilde P_{\omega,\alpha}(\widetilde T_1,\ldots,\widetilde T_n)
:=\widetilde{P_{\omega,\alpha}}(\widetilde T_1,\ldots,\widetilde T_n),
\qquad -1\leq\alpha\leq1,\ \alpha\ne0.
\]
Here, the right-hand side is understood in the sense of \eqref{eq:extension}. The ordinary power mean is norm-continuous by the estimate in the Introduction. The following proposition gives an exact formula for every positive cut. It allows us to apply a matrix inequality to each tuple in the cut.

\begin{proposition}\label{prop:fuzzy-power-cut}
For every $0<\eta\leq1$,
\begin{equation}\label{eq:fuzzy-power-cut}
[\widetilde P_{\omega,\alpha}(\widetilde T_1,\ldots,\widetilde T_n)]_\eta
=\{P_{\omega,\alpha}(T_1,\ldots,T_n):(T_1,\ldots,T_n)\in\mathcal C_\eta\}.
\end{equation}
\end{proposition}

\begin{proof}
The matrix power mean $P_{\omega,\alpha}$ is norm-continuous by the estimate in the Introduction. Thus, Proposition~\ref{prop:cut-extension} with $F=P_{\omega,\alpha}$ gives \eqref{eq:fuzzy-power-cut}. The monotonicity and homogeneity used in that estimate are established for these means in \cite[Theorem 2.1 and Example 2.4]{HiaiSeoWada}.
\end{proof}

For a fuzzy positive definite matrix $\widetilde T$, the fuzzy power $\widetilde T^{\,r}$ is the extension of $T\mapsto T^r$. In Section~3, each extremum is taken over a compact cut and a continuous function. The extreme value theorem therefore applies.

\section{Fuzzy Ando--Hiai inequalities}

The next theorem gives lower- and upper-endpoint estimates for the eigenvalue products in the fuzzy Ando--Hiai inequality. It applies to every cut and every partial product of the largest eigenvalues.

\begin{theorem}\label{thm:fuzzy-log}
Let $\widetilde T_1$ and $\widetilde T_2$ be fuzzy positive definite matrices. Let $0\leq\alpha\leq1$ and $r\geq1$. Put
\[
\mathcal A_\eta=[\widetilde T_1^{\,r}\mathbin{\widetilde{\sharp}_{\alpha}}\widetilde T_2^{\,r}]_\eta,
\qquad
\mathcal B_\eta=[(\widetilde T_1\mathbin{\widetilde{\sharp}_{\alpha}}\widetilde T_2)^r]_\eta.
\]
Then, for every $0<\eta\leq1$ and $k=1,\ldots,d$, the following statements hold:
\begin{align}
&\text{(i)}\quad
\min_{T\in\mathcal A_\eta}\prod_{j=1}^k\lambda_j(T)
\leq\min_{T\in\mathcal B_\eta}\prod_{j=1}^k\lambda_j(T),
\label{eq:min-log}\\
&\text{(ii)}\quad
\max_{T\in\mathcal A_\eta}\prod_{j=1}^k\lambda_j(T)
\leq\max_{T\in\mathcal B_\eta}\prod_{j=1}^k\lambda_j(T).
\label{eq:max-log}
\end{align}
Moreover, equality holds in both inequalities when $k=d$.
\end{theorem}

\begin{proof}
Fix $\eta$ and $k$. By Proposition~\ref{prop:cut-extension},
\[
\mathcal A_\eta
=\{T_1^r\sharp_\alpha T_2^r:(T_1,T_2)\in\mathcal C_\eta\},
\quad
\mathcal B_\eta
=\{(T_1\sharp_\alpha T_2)^r:(T_1,T_2)\in\mathcal C_\eta\}.
\]
For Hermitian matrices, Weyl's eigenvalue inequality gives
\[
|\lambda_j(T)-\lambda_j(T')|\leq\|T-T'\|,
\qquad j=1,\ldots,d.
\]
Thus, the eigenvalue products in the minima and maxima are continuous on
$\mathcal C_\eta$. Since $\mathcal C_\eta$ is compact, all four extrema
are attained. By \eqref{eq:AH-log},
\begin{equation}\label{eq:point-log}
\prod_{j=1}^k\lambda_j(T_1^r\sharp_\alpha T_2^r)
\leq
\prod_{j=1}^k\lambda_j((T_1\sharp_\alpha T_2)^r)
\end{equation}
for every $(T_1,T_2)\in\mathcal C_\eta$.

We also prove the equality for $k=d$. By \eqref{eq:geom},
\[
\begin{aligned}
\det(T_1\sharp_\alpha T_2)
&=\det(T_1)\det(T_1^{-1/2}T_2T_1^{-1/2})^\alpha\\
&=\det(T_1)^{1-\alpha}\det(T_2)^\alpha.
\end{aligned}
\]
Consequently,
\[
\begin{aligned}
\det(T_1^r\sharp_\alpha T_2^r)
&=\det(T_1)^{r(1-\alpha)}\det(T_2)^{r\alpha}\\
&=\det((T_1\sharp_\alpha T_2)^r).
\end{aligned}
\]
The two determinant functions therefore agree on the same compact set $\mathcal C_\eta$. Their minima are equal, and their maxima are equal. This proves the assertion for $k=d$.

Choose $(T_1^{(0)},T_2^{(0)})\in\mathcal C_\eta$ such that
$(T_1^{(0)}\sharp_\alpha T_2^{(0)})^r$ attains the minimum over $\mathcal B_\eta$. Then
\[
\begin{aligned}
\min_{T\in\mathcal A_\eta}\prod_{j=1}^k\lambda_j(T)
&\leq\prod_{j=1}^k\lambda_j((T_1^{(0)})^r\sharp_\alpha(T_2^{(0)})^r)
&&\text{(by the definition of the minimum)}\\
&\leq\prod_{j=1}^k\lambda_j((T_1^{(0)}\sharp_\alpha T_2^{(0)})^r)
&&\text{(by \eqref{eq:point-log})}\\
&=\min_{T\in\mathcal B_\eta}\prod_{j=1}^k\lambda_j(T)
&&\text{(by the choice of the pair).}
\end{aligned}
\]
This proves (i), which is \eqref{eq:min-log}. Next, we prove (ii). Choose $(T_1^{(1)},T_2^{(1)})\in\mathcal C_\eta$ such that
$(T_1^{(1)})^r\sharp_\alpha(T_2^{(1)})^r$ attains the maximum over $\mathcal A_\eta$. Then
\[
\begin{aligned}
\max_{T\in\mathcal A_\eta}\prod_{j=1}^k\lambda_j(T)
&=\prod_{j=1}^k\lambda_j((T_1^{(1)})^r\sharp_\alpha(T_2^{(1)})^r)
&&\text{(by the choice of the pair)}\\
&\leq\prod_{j=1}^k\lambda_j((T_1^{(1)}\sharp_\alpha T_2^{(1)})^r)
&&\text{(by \eqref{eq:point-log})}\\
&\leq\max_{T\in\mathcal B_\eta}\prod_{j=1}^k\lambda_j(T)
&&\text{(by the definition of the maximum).}
\end{aligned}
\]
This proves (ii), which is \eqref{eq:max-log}.
\end{proof}

The next example gives numerical values on one nontrivial cut. The reported maximum ratio is less than $1$, so the inequality is strict at every sampled grid point. The computation also checks the determinant identity.

\begin{example}\label{ex:two-dimensional-cut}
For $|x|,|y|\leq1$, put
\[
T_1(x)=\begin{pmatrix}2+0.35x&0.12x\\0.12x&1.3-0.15x\end{pmatrix},\qquad
T_2(y)=\begin{pmatrix}1.6+0.12y&0.25-0.18y\\0.25-0.18y&2.4+0.2y\end{pmatrix}.
\]
For $z=(z_1,z_2)^t$, use $2|z_1||z_2|\leq|z_1|^2+|z_2|^2$. Also, $0.07\leq0.25-0.18y\leq0.43$. These inequalities give
\[
\begin{aligned}
z^*T_1(x)z
&\geq(2+0.35x-0.12|x|)|z_1|^2\\
&\quad +(1.3-0.15x-0.12|x|)|z_2|^2\\
&\geq1.03\|z\|^2,\\
z^*T_2(y)z
&\geq(1.35+0.30y)|z_1|^2+(2.15+0.38y)|z_2|^2\\
&\geq1.05\|z\|^2.
\end{aligned}
\]
Thus, $T_1(x)\geq1.03I$ and $T_2(y)\geq1.05I$ for $|x|,|y|\leq1$. Both parameterizations are injective because their $(1,1)$ entries are strictly increasing. Define fuzzy matrices by
\[
\mu_{\widetilde T_1}(T_1(x))=1-|x|,\qquad
\mu_{\widetilde T_2}(T_2(y))=1-|y|
\quad (|x|,|y|\leq1),
\]
and set both membership functions equal to $0$ outside the indicated matrix curves. They are normal because their values at $T_1(0)$ and $T_2(0)$ are $1$. For every $0<\eta\leq1$,
\[
[\widetilde T_1]_\eta=\{T_1(x):|x|\leq1-\eta\},
\qquad
[\widetilde T_2]_\eta=\{T_2(y):|y|\leq1-\eta\}.
\]
Both cuts are continuous images of compact intervals. They are compact and closed. Hence, both membership functions are upper semicontinuous. Take $\eta=1/2$, $\alpha=0.4$, and $r=2$. For each pair $(x,y)$ in the grid, put
\[
T_3=T_1(x)^2\sharp_{0.4}T_2(y)^2,\qquad
T_4=(T_1(x)\sharp_{0.4}T_2(y))^2.
\]
The accompanying Python script evaluates a $101\times101$ grid on the $1/2$-cut. It reports the smallest and largest values of $\lambda_1(T_3)/\lambda_1(T_4)$ and the largest determinant error. The output is summarized in Table~\ref{tab:python-check}. These finite computations illustrate the theorem. They do not replace its proof.
\end{example}

\begin{table}[ht]
\centering
\small
\caption{Numerical check on a $101\times101$ grid in the $1/2$-cut.}
\label{tab:python-check}
\begin{tabular}{lr}
\toprule
Quantity & Value \\
\midrule
Number of grid points & 10,201 \\
Minimum of $\lambda_1(T_3)/\lambda_1(T_4)$ & 0.988684 \\
Maximum of $\lambda_1(T_3)/\lambda_1(T_4)$ & 0.999454 \\
Maximum of $|\det(T_3)/\det(T_4)-1|$ & $4.55\times10^{-15}$ \\
\bottomrule
\end{tabular}
\end{table}

The following corollary gives the fuzzy cut form of the usual implication in the Ando--Hiai inequality. It preserves the Loewner-order conclusion for every pair in each cut.

\begin{corollary}
Let $\widetilde T_1$ and $\widetilde T_2$ be fuzzy positive definite matrices. Let $0\leq\alpha\leq1$ and $r\geq1$. Suppose that
\[
[\widetilde T_1\mathbin{\widetilde{\sharp}_{\alpha}}\widetilde T_2]_\eta
\subseteq\{T\in\mathbb P_d:T\leq I\}
\quad\text{for every }0<\eta\leq1.
\]
Then
\[
[\widetilde T_1^{\,r}\mathbin{\widetilde{\sharp}_{\alpha}}\widetilde T_2^{\,r}]_\eta
\subseteq\{T\in\mathbb P_d:T\leq I\}
\quad\text{for every }0<\eta\leq1.
\]
\end{corollary}

\begin{proof}
Fix $\eta$ and $(T_1,T_2)\in\mathcal C_\eta$. By the hypothesis and \eqref{eq:fuzzy-geom-cut},
$T_1\sharp_\alpha T_2\leq I$. Hence,
\[
T_1^r\sharp_\alpha T_2^r\leq I
\qquad(r\geq1)
\]
(by \eqref{eq:AH-imp}). The result follows from \eqref{eq:fuzzy-geom-cut} applied to the powered fuzzy inputs.
\end{proof}

The next theorem gives the fuzzy form of Seo's complementary inequality. Its bound is uniform on each joint cut and uses the largest inverse norm on that cut.

\begin{theorem}\label{thm:fuzzy-seo}
Let $\widetilde T_1$ and $\widetilde T_2$ be fuzzy positive definite matrices. Let $0\leq\alpha\leq1$ and $0<r\leq1$. Suppose that
\[
[\widetilde T_1\mathbin{\widetilde{\sharp}_{\alpha}}\widetilde T_2]_\eta
\subseteq\{T\in\mathbb P_d:T\leq I\}
\quad\text{for every }0<\eta\leq1.
\]
For $0<\eta\leq1$, put
\begin{equation}\label{eq:seo-constant}
c_\eta=
\max_{T\in[\widetilde T_1\mathbin{\widetilde{\sharp}_{\alpha}}\widetilde T_2]_\eta}
\|T^{-1}\|.
\end{equation}
Then
\begin{equation}\label{eq:fuzzy-seo}
T\leq c_\eta^{\,1-r}I
\quad\text{for every }T\in[\widetilde T_1^{\,r}\mathbin{\widetilde{\sharp}_{\alpha}}\widetilde T_2^{\,r}]_\eta.
\end{equation}
\end{theorem}

\begin{proof}
Fix $0<\eta\leq1$. By Proposition~\ref{prop:cut-extension},
$[\widetilde T_1\mathbin{\widetilde{\sharp}_{\alpha}}\widetilde T_2]_\eta$
is nonempty and compact. The map $T\mapsto\|T^{-1}\|$ is continuous
on $\mathbb P_d$. Thus, the maximum in \eqref{eq:seo-constant} is finite
and attained.

Let $(T_1,T_2)\in\mathcal C_\eta$. By \eqref{eq:Seo},
\[
\begin{aligned}
T_1^r\sharp_\alpha T_2^r
&\leq\bigl\|(T_1\sharp_\alpha T_2)^{-1}\bigr\|^{1-r}I
&&\text{(by \eqref{eq:Seo})}\\
&\leq c_\eta^{1-r}I
&&\text{(by \eqref{eq:seo-constant} and $1-r\geq0$).}
\end{aligned}
\]
The cut formula \eqref{eq:fuzzy-geom-cut} gives \eqref{eq:fuzzy-seo}.
\end{proof}

We now give a cut-uniform form of the reverse inequalities with the generalized Kantorovich constant. The matrix estimates used here are due to Hiai, Seo, and Wada \cite[Theorem 5.2]{HiaiSeoWada}. Our result makes their constants uniform on each fuzzy cut. The proof uses the cut formula and compactness of $\mathcal C_\eta$.

\begin{theorem}\label{thm:fuzzy-K}
Let $\widetilde T_1,\ldots,\widetilde T_n$ be fuzzy positive definite matrices. Let $r\geq1$ and $0<\eta\leq1$. Write $\boldsymbol T=(T_1,\ldots,T_n)$ and set
$\mathcal D_\eta=\mathcal C_\eta\times\{1,\ldots,n\}$. Define
\[
m_\eta=\min_{(\boldsymbol T,j)\in\mathcal D_\eta}\lambda_{\min}(T_j),
\qquad
M_\eta=\max_{(\boldsymbol T,j)\in\mathcal D_\eta}\lambda_1(T_j).
\]
Then $0<m_\eta\leq M_\eta$. In both (i) and (ii), the powered mean and the unpowered mean $T_{0,\pm}$ are formed from the same tuple $\boldsymbol T\in\mathcal C_\eta$. Thus, each estimate compares an element of the corresponding powered cut with the unpowered mean generated by that same tuple. We also have
\begin{equation}\label{eq:cut-bounds}
m_\eta I\leq T_j\leq M_\eta I
\quad\text{for every }(T_1,\ldots,T_n)\in\mathcal C_\eta
\text{ and }j=1,\ldots,n.
\end{equation}
The following statements hold.

\begin{itemize}
\item[(i)] Let $0<\alpha_+\leq1$ and put
$T_{0,+}=P_{\omega,\alpha_+}(T_1,\ldots,T_n)$ for each tuple in $\mathcal C_\eta$.
If $m_\eta=M_\eta$, set $c_{\eta,\alpha_+,r}^{+}=m_\eta^{r-1}$. If $m_\eta<M_\eta$, set
\begin{align*}
c_{\eta,\alpha_+,r}^{+}
=\max_{(T_1,\ldots,T_n)\in\mathcal C_\eta}
&K\left(\frac{M_\eta}{m_\eta}\kappa(T_{0,+}),r\right)\\[-2pt]
&\times K\left(\left[\frac{M_\eta}{m_\eta}\kappa(T_{0,+})\right]^{\alpha_+},r\right)^{1/\alpha_+}\\[-2pt]
&\times\lambda_{\min}(T_{0,+})^{r-1}.
\end{align*}
Then
\begin{equation}\label{eq:fuzzy-K-pos}
P_{\omega,\alpha_+}(T_1^r,\ldots,T_n^r)
\leq c_{\eta,\alpha_+,r}^{+}T_{0,+}
\end{equation}
for every $(T_1,\ldots,T_n)\in\mathcal C_\eta$.

\item[(ii)] Let $-1\leq\alpha_-<0$ and put
$T_{0,-}=P_{\omega,\alpha_-}(T_1,\ldots,T_n)$ for each tuple in $\mathcal C_\eta$.
If $m_\eta=M_\eta$, set $c_{\eta,\alpha_-,r}^{-}=m_\eta^{r-1}$. If $m_\eta<M_\eta$, set
\begin{align*}
c_{\eta,\alpha_-,r}^{-}
=\min_{(T_1,\ldots,T_n)\in\mathcal C_\eta}
&K\left(\frac{M_\eta}{m_\eta}\kappa(T_{0,-}),r\right)^{-1}\\[-2pt]
&\times K\left(\left[\frac{M_\eta}{m_\eta}\kappa(T_{0,-})\right]^{-\alpha_-},r\right)^{1/\alpha_-}\\[-2pt]
&\times\|T_{0,-}\|^{r-1}.
\end{align*}
Then
\begin{equation}\label{eq:fuzzy-K-neg}
P_{\omega,\alpha_-}(T_1^r,\ldots,T_n^r)
\geq c_{\eta,\alpha_-,r}^{-}T_{0,-}
\end{equation}
for every $(T_1,\ldots,T_n)\in\mathcal C_\eta$.
\end{itemize}
\end{theorem}

\begin{proof}
Fix $\eta$. By Proposition~\ref{prop:cut-extension}, for each $j=1,\ldots,n$,
\[
[\widetilde T_j^{\,r}]_\eta
=\{T_j^r:T_j\in[\widetilde T_j]_\eta\}.
\]
Proposition~\ref{prop:fuzzy-power-cut}, applied to the powered fuzzy inputs, now gives
\[
\begin{aligned}
&[\widetilde P_{\omega,\alpha_+}(\widetilde T_1^{\,r},\ldots,\widetilde T_n^{\,r})]_\eta
 =\{P_{\omega,\alpha_+}(T_1^r,\ldots,T_n^r):\boldsymbol T\in\mathcal C_\eta\},\\
&[\widetilde P_{\omega,\alpha_-}(\widetilde T_1^{\,r},\ldots,\widetilde T_n^{\,r})]_\eta
 =\{P_{\omega,\alpha_-}(T_1^r,\ldots,T_n^r):\boldsymbol T\in\mathcal C_\eta\}.
\end{aligned}
\]
Thus, every element of either powered fuzzy cut is obtained from a tuple in $\mathcal C_\eta$. The bounds in (i) and (ii) apply to that tuple and its unpowered mean.

The set $\mathcal C_\eta$ is nonempty and compact. Hence,
$\mathcal D_\eta=\mathcal C_\eta\times\{1,\ldots,n\}$ is compact. The functions
\[
(\boldsymbol T,j)\longmapsto\lambda_{\min}(T_j),\qquad
(\boldsymbol T,j)\longmapsto\lambda_1(T_j)
\]
are continuous on $\mathcal D_\eta$. Since every $T_j$ is positive definite, the first function is positive. The extreme value theorem gives $0<m_\eta$ and $M_\eta<\infty$. For every tuple and every $j$,
\[
m_\eta\leq\lambda_{\min}(T_j)\leq\lambda_1(T_j)\leq M_\eta.
\]
Since $\lambda_{\min}(T_j)\leq\lambda_1(T_j)$, we have $m_\eta\leq M_\eta$. The spectral theorem now gives $m_\eta I\leq T_j\leq M_\eta I$, which is \eqref{eq:cut-bounds}.

The coefficient functions used in $c_{\eta,\alpha_+,r}^{+}$ and $c_{\eta,\alpha_-,r}^{-}$ are continuous. To see this, put $q=M_{\eta}/m_{\eta}$. For $m_{\eta}<M_{\eta}$, define
\[
\begin{aligned}
\Phi_+(T_1,\ldots,T_n)
&=K(q\kappa(T_{0,+}),r)
K((q\kappa(T_{0,+}))^{\alpha_+},r)^{1/\alpha_+}
\lambda_{\min}(T_{0,+})^{r-1},\\
\Phi_-(T_1,\ldots,T_n)
&=K(q\kappa(T_{0,-}),r)^{-1}
K((q\kappa(T_{0,-}))^{-\alpha_-},r)^{1/\alpha_-}
\|T_{0,-}\|^{r-1}.
\end{aligned}
\]
The matrix power means are norm-continuous. The functions $T\mapsto\lambda_1(T)$ and $T\mapsto\lambda_{\min}(T)$ are continuous. Thus, $T_{0,\pm}$ and $\kappa(T_{0,\pm})$ depend continuously on the tuple. Since $q>1$ and $\kappa(T_{0,\pm})\geq1$, we have
\[
q\kappa(T_{0,\pm})>1,\quad
(q\kappa(T_{0,+}))^{\alpha_+}>1,\quad
(q\kappa(T_{0,-}))^{-\alpha_-}>1.
\]
For each fixed $r>1$, formula \eqref{eq:K} is positive and continuous in $h>1$. The limit computed above gives $K(h,1)=1$ for every $h>1$, so positivity and continuity also hold for $r=1$. Thus, for each fixed $r\geq1$, the map $h\mapsto K(h,r)$ is positive and continuous on $(1,\infty)$. In particular, the negative exponent $1/\alpha_-<0$ in $\Phi_-$ is well defined because its base $K(h,r)$ is positive. Hence, $\Phi_+$ and $\Phi_-$ are continuous and strictly positive on $\mathcal C_\eta$. Compactness gives
\[
\max_{\mathcal C_\eta}\Phi_+<\infty,
\qquad
\min_{\mathcal C_\eta}\Phi_->0.
\]
Thus, the maximum and minimum in the definitions of $c^+_{\eta,\alpha_+,r}$ and $c^-_{\eta,\alpha_-,r}$ are attained.

We first prove (i). If $m_\eta=M_\eta$, then \eqref{eq:cut-bounds} gives $T_j=m_\eta I$ for every tuple and every $j$. Thus,
\[
P_{\omega,\alpha_+}(T_1^r,\ldots,T_n^r)
=m_\eta^rI
=m_\eta^{r-1}T_{0,+}
\]
(by homogeneity and normalization). This proves (i) in this case.

Now, assume that $m_\eta<M_\eta$. For a fixed tuple, apply Hiai--Seo--Wada's inequality \cite[Theorem 5.2]{HiaiSeoWada}, stated in \eqref{eq:Hiai-pos}, with $m=m_\eta$, $M=M_\eta$, and $\alpha=\alpha_+$. Then
\[
\begin{aligned}
P_{\omega,\alpha_+}(T_1^r,\ldots,T_n^r)
&\leq K\left(\frac{M_\eta}{m_\eta}\kappa(T_{0,+}),r\right)\\
&\quad\times K\left(\left[\frac{M_\eta}{m_\eta}\kappa(T_{0,+})\right]^{\alpha_+},r\right)^{1/\alpha_+}\\
&\quad\times\lambda_{\min}(T_{0,+})^{r-1}T_{0,+}\\
&\leq c_{\eta,\alpha_+,r}^{+}T_{0,+}
\qquad\text{(by the definition of $c_{\eta,\alpha_+,r}^{+}$).}
\end{aligned}
\]
This proves (i), namely \eqref{eq:fuzzy-K-pos}.

Next, we prove (ii). If $m_\eta=M_\eta$, the same scalar calculation gives
\[
P_{\omega,\alpha_-}(T_1^r,\ldots,T_n^r)
=m_\eta^rI
=m_\eta^{r-1}T_{0,-}.
\]
This proves (ii) in this case.

Assume that $m_\eta<M_\eta$. Apply Hiai--Seo--Wada's inequality \cite[Theorem 5.2]{HiaiSeoWada}, stated in \eqref{eq:Hiai-neg}, with $m=m_\eta$, $M=M_\eta$, and $\alpha=\alpha_-$. Then
\[
\begin{aligned}
P_{\omega,\alpha_-}(T_1^r,\ldots,T_n^r)
&\geq K\left(\frac{M_\eta}{m_\eta}\kappa(T_{0,-}),r\right)^{-1}\\
&\quad\times K\left(\left[\frac{M_\eta}{m_\eta}\kappa(T_{0,-})\right]^{-\alpha_-},r\right)^{1/\alpha_-}\\
&\quad\times\|T_{0,-}\|^{r-1}T_{0,-}\\
&\geq c_{\eta,\alpha_-,r}^{-}T_{0,-}
\qquad\text{(by the definition of $c_{\eta,\alpha_-,r}^{-}$).}
\end{aligned}
\]
This proves (ii), namely \eqref{eq:fuzzy-K-neg}.
\end{proof}

\section*{Declarations}
\begin{itemize}
\item \textbf{Author contributions.}
Wasim Audeh and Hamid Reza Moradi identified the research problem and developed the main mathematical ideas. They carried out the mathematical investigations and wrote the theoretical parts of the manuscript. Mona Moradi developed the fuzzy-set framework used in the paper. She formulated the approach for extending the operator inequalities to the fuzzy setting. She also developed the Python code and performed the numerical experiments.
\item \textbf{Conflict of interest.}
The authors declare that they have no conflict of interest.
\item \textbf{Funding.}
The authors received no funding for this work.
\item \textbf{Data availability.}
No external datasets were generated or analysed during this study.
\item \textbf{Code availability.}
The Python script \texttt{fuzzy\_ando\_hiai.py}, together with instructions for running it, is provided as ancillary material accompanying this manuscript. The script requires Python 3.9 or later and NumPy. It reproduces the numerical values reported in Table~\ref{tab:python-check}.
\end{itemize}

\end{document}